\documentclass[11pt,reqno]{amsart}
\usepackage[T1]{fontenc}
\usepackage[utf8]{inputenc}
\usepackage{lmodern}
\usepackage{microtype}
\usepackage{amssymb}
\usepackage{enumitem}
\usepackage{hyperref}

\hypersetup{colorlinks=true, allcolors=black,
  pdftitle={A sharp bound for the dimension of commutative matrix algebras with a given nilpotency index},
  pdfauthor={Viktor Shchastnyi}}

\theoremstyle{plain}
\newtheorem{theorem}{Theorem}[section]
\newtheorem{lemma}[theorem]{Lemma}
\newtheorem{proposition}[theorem]{Proposition}
\newtheorem{corollary}[theorem]{Corollary}
\theoremstyle{definition}
\newtheorem{notation}[theorem]{Notation}
\newtheorem{remark}[theorem]{Remark}

\DeclareMathOperator{\End}{End}
\DeclareMathOperator{\Hom}{Hom}
\DeclareMathOperator{\GL}{GL}
\DeclareMathOperator{\rad}{rad}
\DeclareMathOperator{\Ann}{Ann}
\DeclareMathOperator{\rk}{rk}
\DeclareMathOperator{\Img}{im}
\newcommand{\F}{\mathbb{F}}
\newcommand{\LA}{\mathcal{A}}
\newcommand{\ang}[1]{\langle #1\rangle}

\begin{document}

\title[Dimension of commutative matrix algebras]{A sharp bound for the dimension of commutative matrix algebras with a given nilpotency index}
\author{Viktor Shchastnyi}
\address{Department of Higher Algebra, Faculty of Mechanics and Mathematics, Moscow State University, Moscow, Russia}
\email{shchastnyiva@my.msu.ru}

\begin{abstract}
Let $\mathbb{F}$ be an arbitrary field.
We prove that the dimension of a commutative nilpotent subalgebra of nilpotency index $k$ in the matrix algebra $M_n(\mathbb{F})$ does not exceed $n-1+\lfloor(n-k)^2/4\rfloor$, and that this bound is sharp for every $2\le k\le n$.
We also obtain a refinement of this bound that takes into account the dimension of the common kernel of the matrices in the subalgebra and the codimension of the sum of their images.
As a consequence, the dimension of a commutative subalgebra of $M_n(\mathbb{F})$ whose radical has nilpotency index $k\ge2$ does not exceed $n+\lfloor(n-k)^2/4\rfloor$.
For $k=2$ this gives Schur's bound $\lfloor n^2/4\rfloor+1$.
We describe the subalgebras for which equality is attained.
For $2\le k\le n-2$ and for each of these two bounds, the subalgebras of maximum dimension form a single conjugacy class if $n-k$ is even and two conjugacy classes if $n-k$ is odd.
This answers a question of Gustafson about a sharper form of Schur's inequality that takes into account the nilpotency index of the radical.
\end{abstract}

\maketitle

\section{Introduction}
\label{sec:intro}
Let $\F$ be an arbitrary field, let $n\ge2$, and let $M_n(\F)$ be the algebra of $n\times n$ matrices over $\F$.
By Schur's theorem~\cite{Schur1905}, the dimension of a commutative subalgebra of $M_n(\mathbb C)$ does not exceed $\lfloor n^2/4\rfloor+1$, and this bound is attained.
Jacobson~\cite{Jacobson1944} extended this theorem to an arbitrary field.
In particular, the dimension of a commutative nilpotent subalgebra of $M_n(\F)$ does not exceed $\lfloor n^2/4\rfloor$.

Gustafson~\cite{Gustafson1976} gave another proof of Schur's inequality, based on the theory of modules over local algebras.
In the same paper he showed that the dimension of a maximal (with respect to inclusion) commutative subalgebra of $M_n(\F)$ is greater than $n^{2/3}$.
Laffey~\cite{Laffey} proved that the dimension of such a subalgebra is greater than $(2n)^{2/3}-1$, which improves Gustafson's bound for $n\ge3$.
Thus the dimension $d$ of a maximal commutative subalgebra of $M_n(\F)$ satisfies the inequalities
\[
 (2n)^{2/3}-1<d\le\left\lfloor\frac{n^2}{4}\right\rfloor+1 .
\]
Moreover, there exist maximal commutative subalgebras of dimension less than $n$.
The first example, a subalgebra of dimension $13$ in $M_{14}(\F)$, was constructed by Courter~\cite{Courter}.

The list of open questions in~\cite[Section~5, Question~(b)]{Gustafson1976} asks whether there is a sharper form of Schur's inequality that takes into account the nilpotency index of the radical of the algebra.
For Lie nilpotent subalgebras of $M_n(\F)$ with a given Lie nilpotency index, a sharp dimension bound was obtained in~\cite{SBWZ}.
For commutative subalgebras that bound coincides with Schur's inequality and does not depend on the nilpotency index of the radical.

In this paper we answer Gustafson's question.
Recall that the nilpotency index of a nilpotent algebra $S$ is the smallest number $k$ such that the product of any $k$ elements of $S$ is zero.
Our main result is the following inequality.
If $S\subseteq M_n(\F)$ is a commutative nilpotent subalgebra of nilpotency index $k\ge2$, then
\begin{equation}\label{eq:intro-nil}
 \dim_{\F}S\le k-2+\left\lfloor\frac{(n-k+2)^2}{4}\right\rfloor
 =n-1+\left\lfloor\frac{(n-k)^2}{4}\right\rfloor ,
\end{equation}
and this bound is sharp for every $2\le k\le n$.
If $\LA\subseteq M_n(\F)$ is a commutative subalgebra whose radical has nilpotency index $k\ge2$, then
\begin{equation}\label{eq:intro-gen}
 \dim_{\F}\LA\le k-1+\left\lfloor\frac{(n-k+2)^2}{4}\right\rfloor
 =n+\left\lfloor\frac{(n-k)^2}{4}\right\rfloor ,
\end{equation}
and this bound is sharp as well.
The right-hand side of~\eqref{eq:intro-gen} equals $\lfloor n^2/4\rfloor+1$ for $k=2$, does not increase as $k$ grows, and equals $n$ for $k=n$.
There are no restrictions on the characteristic or the cardinality of the field $\F$.

Inequality~\eqref{eq:intro-nil} is obtained in Theorem~\ref{th:gust} together with a refinement.
Let $\mu$ be the dimension of the space of vectors $v\in\F^n$ such that $Av=0$ for all $A\in S$, and let $\nu$ be the codimension of the linear span of all vectors $Av$ with $A\in S$ and $v\in\F^n$.
Then for each $r\in\{\mu,\nu\}$ we have
\begin{equation}\label{eq:intro-sign}
 \dim_{\F}S\le k-2+r(n-k+2-r).
\end{equation}
The proof uses only linear algebra.
Inequality~\eqref{eq:intro-gen} is proved in Theorem~\ref{th:general}.
Its proof does not use extensions of the ground field and relies on a bound for local algebras, given in Proposition~\ref{pr:local}, that takes into account the degree of the residue field.
Together with the argument at the end of Section~\ref{sec:general}, it also yields Schur's inequality for an arbitrary commutative subalgebra of $M_n(\F)$.

Let $a,b$ be positive integers with $a+b=n-k+2$.
For the subalgebra $S_{a,b}$ from Notation~\ref{not:Sab} we have $\mu=a$ and $\nu=b$, and equality in~\eqref{eq:intro-sign} is attained for both values of $r$.
Equality in~\eqref{eq:intro-nil} for $S_{a,b}$ and equality in~\eqref{eq:intro-gen} for the algebra $\F E\oplus S_{a,b}$, where $E$ is the identity matrix, are attained if and only if $|a-b|\le1$.
All the subalgebras $S_{a,b}$ are maximal with respect to inclusion among the commutative nilpotent subalgebras of $M_n(\F)$.

In Theorem~\ref{th:equal} we prove that there are no other cases of equality in~\eqref{eq:intro-sign} with $r\ge2$.
If $r\ge2$ and equality is attained in~\eqref{eq:intro-sign}, then $\mu+\nu=n-k+2$ and the subalgebra $S$ is conjugate to $S_{\mu,\nu}$.
For $2\le k\le n-2$ this yields a description of all subalgebras for which equality is attained in~\eqref{eq:intro-nil} and of all subalgebras for which equality is attained in~\eqref{eq:intro-gen}.
In each of these two cases, the subalgebras of maximum dimension form a single conjugacy class if $n-k$ is even and two conjugacy classes if $n-k$ is odd.
For $k=2$ this agrees with Schur's theorem on commutative subalgebras of maximum dimension.
The cases $k=n$ and $k=n-1$ are treated separately.

The paper is organized as follows.
Section~\ref{sec:pre} contains notation and preliminaries.
In Section~\ref{sec:Sab} we construct the subalgebras $S_{a,b}$.
In Section~\ref{sec:nil} we prove the bound for nilpotent subalgebras, and in Section~\ref{sec:general} we extend it to arbitrary commutative subalgebras.
The cases of equality are studied in Section~\ref{sec:equal}.

\section{Notation and preliminaries}
\label{sec:pre}
Let $\F$ be an arbitrary field.
We set $V=\F^n$ and denote by $e_1,\ldots,e_n$ the standard basis of the space $V$ of column vectors.
For vector spaces $U,W$ over $\F$, we denote by $\Hom_{\F}(U,W)$ the space of all $\F$-linear maps from $U$ to $W$, by $\End_{\F}(U)=\Hom_{\F}(U,U)$ the endomorphism algebra of $U$, and by $U^*=\Hom_{\F}(U,\F)$ the dual space.
We identify the matrix algebra $M_n(\F)$ with $\End_{\F}(V)$.
We denote by $E$ the $n\times n$ identity matrix and by $\ang{\,\cdot\,}$ the linear span over $\F$.
For two $\F$-algebras $\LA$ and $\LA'$, we write $\LA\simeq\LA'$ if they are isomorphic over $\F$.
For subalgebras $S_1,S_2\subseteq M_n(\F)$, we write $S_1\sim S_2$ if they are conjugate, that is, if $S_2=PS_1P^{-1}$ for some matrix $P\in\GL_n(\F)$.

For a finite-dimensional associative $\F$-algebra $\mathcal N$ and a positive integer $r$, we denote by $\mathcal N^r$ the linear span of all products $a_1\cdots a_r$ with $a_1,\ldots,a_r\in\mathcal N$.
The algebra $\mathcal N$ is called \emph{nilpotent} if $\mathcal N^r=\{0\}$ for some $r\ge1$.
The smallest such $r$ is called the \emph{nilpotency index} of $\mathcal N$.
A commutative nilpotent subalgebra $S\subseteq M_n(\F)$ is always called \emph{maximal} if it is maximal with respect to inclusion among all commutative nilpotent subalgebras of $M_n(\F)$.

Let $S\subseteq M_n(\F)$ be a subalgebra, let $U\subseteq V$ be a subspace, and let $x\in V$.
For $i\ge1$ we set
\[
 S^iU=\ang{Au\mid A\in S^i,\ u\in U},\qquad S^ix=\{Ax\mid A\in S^i\},
\]
and we also set $S^0U=U$ and $S^0x=\F x$.
We write $SU$ and $Sx$ instead of $S^1U$ and $S^1x$.
Set
\begin{equation}\label{eq:munu}
\begin{gathered}
 \Ann_V(S)=\{v\in V\mid Av=0\ \text{ for all }A\in S\},\\
 \mu(S)=\dim_{\F}\Ann_V(S),\qquad \nu(S)=\dim_{\F}(V/SV).
\end{gathered}
\end{equation}
If $A_1,\ldots,A_l$ is a basis of $S$, then $SV$ is spanned by all columns of the matrices $A_1,\ldots,A_l$, and $\Ann_V(S)$ is the solution space of the system $A_1v=\cdots=A_lv=0$.
Therefore
\[
 \nu(S)=n-\rk\begin{pmatrix}A_1&\cdots&A_l\end{pmatrix},
 \qquad
 \mu(S)=n-\rk\begin{pmatrix}A_1\\[-2pt]\vdots\\[-2pt] A_l\end{pmatrix}.
\]
When $S$ is replaced by $PSP^{-1}$, the spaces $SV$ and $\Ann_V(S)$ are replaced by $P(SV)$ and $P\Ann_V(S)$, so the numbers $\mu(S)$ and $\nu(S)$, like the dimension and the nilpotency index, are invariant under conjugation.
For maximal commutative nilpotent subalgebras, the numbers $\nu(S)$ and $\mu(S)$ are the first and the third entries of the Kravchuk signature~\cite[Chapter~2, \S\S5--7]{ST}.

\begin{lemma}\label{lem:chain}
Let $S\subseteq M_n(\F)$ be a nilpotent subalgebra of nilpotency index $k\ge2$.
Then $k\le n$, $\dim_{\F}S\ge k-1$, and
\[
 0\ne S^{k-1}V\subseteq\Ann_V(S),\qquad SV\ne V .
\]
In particular, $\mu(S)\ge1$ and $\nu(S)\ge1$.
\end{lemma}
\begin{proof}
Since $S^k=0$ and $S^{k-1}\ne0$, we have $0\ne S^{k-1}V\subseteq\Ann_V(S)$.
If $S^{i+1}V=S^iV$ for some $0\le i\le k-1$, then $S^iV=S^{i+j}V$ for all $j\ge1$, whence $S^iV=S^kV=0$.
This is impossible, because $S^iV\supseteq S^{k-1}V\ne0$.
Hence all inclusions in the chain
\[
 V\supset SV\supset S^2V\supset\cdots\supset S^{k-1}V\supset S^kV=0
\]
are strict, which gives $SV\ne V$ and $k\le n$.
Similarly, the equality $S^{i+1}=S^i$ for some $1\le i\le k-1$ would imply $S^i=S^k=0$.
Therefore all inclusions in the chain $S\supset S^2\supset\cdots\supset S^{k-1}\supset0$ are strict, and $\dim_{\F}S\ge k-1$.
\end{proof}

For an operator $A\in\End_{\F}(V)$, we denote by $A^*$ the dual operator $f\mapsto f\circ A$ on $V^*$.
For a subalgebra $S\subseteq M_n(\F)$, we set $S^*=\{A^*\mid A\in S\}\subseteq\End_{\F}(V^*)$.
In the basis of $V^*$ dual to the standard one, the matrix of $A^*$ is the transpose $A^T$.
Thus $S^*$ is identified with the subalgebra $\{A^T\mid A\in S\}$ of $M_n(\F)$, and the numbers~\eqref{eq:munu} are defined for it.
Moreover, $(S^*)^*=S$, and $S_1\sim S_2$ implies $S_1^*\sim S_2^*$.
For a subspace $U\subseteq V$, we denote by $U^\perp$ its annihilator in $V^*$, that is,
\[
 U^\perp=\{f\in V^*\mid f(u)=0\ \text{ for all }u\in U\}.
\]

\begin{lemma}\label{lem:dual}
Let $S\subseteq M_n(\F)$ be a commutative nilpotent subalgebra of nilpotency index $k$.
Then $S^*$ is a commutative nilpotent subalgebra of nilpotency index $k$, and
\[
 \dim_{\F}S^*=\dim_{\F}S,\qquad \Ann_{V^*}(S^*)=(SV)^\perp,\qquad S^*V^*=\Ann_V(S)^\perp .
\]
In particular, $\mu(S^*)=\nu(S)$ and $\nu(S^*)=\mu(S)$.
\end{lemma}
\begin{proof}
The map $A\mapsto A^*$ is linear and injective, and $(AB)^*=B^*A^*$ for all $A,B\in\End_{\F}(V)$.
Therefore $S^*$ is a commutative subalgebra of the same dimension as $S$, and $(S^*)^i=(S^i)^*$ for all $i\ge1$.
This implies the statement about the nilpotency index.
For $f\in V^*$, the equality $A^*f=0$ means that $f(Av)=0$ for all $v\in V$.
Therefore $f\in\Ann_{V^*}(S^*)$ if and only if $f$ vanishes on $SV$.
Next, the subspace $S^*V^*$ is spanned by the functionals $f\circ A$ with $f\in V^*$ and $A\in S$.
A vector $v\in V$ is annihilated by all such functionals if and only if $Av=0$ for all $A\in S$.
Consequently, $S^*V^*=\Ann_V(S)^\perp$.
Finally, $\dim_{\F}(SV)^\perp=\nu(S)$ and $\dim_{\F}(V^*/\Ann_V(S)^\perp)=\mu(S)$.
\end{proof}

Let $\LA$ be a finite-dimensional commutative $\F$-algebra.
The set of all nilpotent elements of $\LA$ is a nilpotent ideal that contains every nilpotent ideal of $\LA$.
This ideal is called the \emph{radical} of $\LA$ and is denoted by $\rad\LA$.
A commutative algebra with identity is called \emph{local} if it has exactly one maximal ideal.
For a finite-dimensional local algebra, this ideal coincides with its radical.

The following lemma will be used in Sections~\ref{sec:general} and~\ref{sec:equal}.
It reduces the problem of bounding the dimension of a commutative subalgebra with identity to that of bounding the dimensions of its local summands.

\begin{lemma}[Peirce decomposition]\label{lem:decomp}
Let $\LA\subseteq M_n(\F)$ be a commutative subalgebra containing $E$.
Then $\LA$ contains a complete system of pairwise orthogonal idempotents $\epsilon_1,\ldots,\epsilon_l$, that is, a set of nonzero matrices satisfying
\begin{equation}\label{eq:idemp}
 \epsilon_i^2=\epsilon_i,\qquad \epsilon_1+\cdots+\epsilon_l=E,\qquad \epsilon_i\epsilon_j=0,\quad i\ne j,
\end{equation}
such that all summands $\LA_i=\epsilon_i\LA$ of the Peirce decomposition
\begin{equation}\label{eq:decomp}
 \LA=\LA_1\oplus\cdots\oplus\LA_l
\end{equation}
are local algebras.
Moreover, $\rad\LA=J_1\oplus\cdots\oplus J_l$, where $J_i=\rad\LA_i$, and the quotient algebra $\LA_i/J_i$ is a finite extension of the field $\F$.
If $\dim_{\F}(\LA_i/J_i)=1$, then $\LA_i=\F\epsilon_i\oplus J_i$.
\end{lemma}
\begin{proof}
A finite-dimensional commutative algebra with identity is an Artinian ring and therefore decomposes into a direct sum of finitely many local algebras~\cite[Theorem~8.7]{AM}.
The identity elements $\epsilon_i$ of these summands satisfy~\eqref{eq:idemp}, and the summands themselves are equal to $\epsilon_i\LA$, which gives~\eqref{eq:decomp}.
The quotient $\LA_i/J_i$ of the local algebra $\LA_i$ by its maximal ideal is a field that is finite-dimensional over $\F$.
The ideal $J_1\oplus\cdots\oplus J_l$ is nilpotent, and the quotient algebra by it is isomorphic to the direct sum of the fields $\LA_i/J_i$ and contains no nonzero nilpotent elements.
Consequently, this ideal is equal to $\rad\LA$.
The last statement follows from the equality $\F\epsilon_i\cap J_i=0$.
\end{proof}

\section{The subalgebras \texorpdfstring{$S_{a,b}$}{S(a,b)}}
\label{sec:Sab}
In this section we construct subalgebras for which equality is attained in the bounds proved below.

\begin{notation}\label{not:Sab}
Let $2\le k\le n$, and let $a,b$ be positive integers such that $a+b=n-k+2$.
Choose a basis
\[
 e_1,\ldots,e_k,\quad w_1,\ldots,w_{a-1},\quad u_1,\ldots,u_{b-1}
\]
of $V$ and set
\[
 K_0=\ang{e_1,w_1,\ldots,w_{a-1}},\qquad
 D_0=\ang{e_1,\ldots,e_{k-1},w_1,\ldots,w_{a-1}} .
\]
For $a=1$ there are no vectors $w_i$, and for $b=1$ there are no vectors $u_i$.
Define an operator $T\in\End_{\F}(V)$ by
\[
 Te_1=0,\qquad Te_i=e_{i-1},\quad 2\le i\le k,\qquad Tw_i=0,\qquad Tu_i=0 .
\]
Set
\begin{gather*}
 \Sigma=\{H\in\End_{\F}(V)\mid H(D_0)=0,\ H(V)\subseteq K_0\},\\
 S_{a,b}=\ang{T,T^2,\ldots,T^{k-1}}+\Sigma .
\end{gather*}
\end{notation}

Subalgebras constructed from different bases of $V$ are conjugate.
We denote any of them by $S_{a,b}$.
An operator in $\Sigma$ is determined by an arbitrary choice of the images of $e_k,u_1,\ldots,u_{b-1}$ in $K_0$ and is zero on the other basis vectors.
In the basis $e_1,w_1,\ldots,w_{a-1},e_2,\ldots,e_k,u_1,\ldots,u_{b-1}$ the matrices of the operators in $S_{a,b}$ are strictly upper triangular.
For $a=b=1$ we have $k=n$ and $S_{1,1}=\ang{T,\ldots,T^{n-1}}$, where $T$ is a nilpotent Jordan block of order $n$.

\begin{lemma}\label{lem:Sab}
The subspace $S_{a,b}$ is a commutative nilpotent subalgebra of $M_n(\F)$ of nilpotency index $k$.
Moreover,
\[
 \dim_{\F}S_{a,b}=k-2+ab,\qquad \Ann_V(S_{a,b})=K_0,\qquad S_{a,b}V=D_0,
\]
so that $\mu(S_{a,b})=a$ and $\nu(S_{a,b})=b$.
In addition, $(S_{a,b})^*\sim S_{b,a}$.
\end{lemma}
\begin{proof}
We have $\dim_{\F}K_0=a$, $\dim_{\F}D_0=n-b$, and $K_0\subseteq D_0$.
Moreover, $T(K_0)=0$ and $T(V)=\ang{e_1,\ldots,e_{k-1}}\subseteq D_0$.
Hence
\[
 \Sigma^2=0,\qquad T\Sigma=0,\qquad \Sigma T=0 .
\]
Therefore $S_{a,b}$ is a commutative subalgebra.
Since $T^k=0$ and $T^{k-1}e_k=e_1$, its nilpotency index is $k$.

The operators in $\Sigma$ correspond to all linear maps $V/D_0\to K_0$, so $\dim_{\F}\Sigma=ab$.
The operator $T^{k-1}$ maps $e_k$ to $e_1$ and is zero on the other basis vectors, so $T^{k-1}\in\Sigma$.
For $k\ge3$ the operators $T,\ldots,T^{k-2}$ are linearly independent modulo $\Sigma$, because their values at the vector $e_{k-1}\in D_0$ are $e_{k-2},\ldots,e_1$, respectively.
For $k=2$ we have $S_{a,b}=\Sigma$.
Thus $\dim_{\F}S_{a,b}=k-2+ab$.

The description of $\Sigma$ implies that $\Sigma V=K_0$ and $\Ann_V(\Sigma)=D_0$.
Therefore
\[
 S_{a,b}V=T(V)+K_0=D_0,\qquad
 \Ann_V(S_{a,b})=\{x\in D_0\mid Tx=0\}=K_0 .
\]

We now prove the last statement.
Let $e_i^*,w_i^*,u_i^*$ be the basis of $V^*$ dual to the chosen basis of $V$.
Set
\begin{gather*}
 e_i'=e_{k+1-i}^*,\quad 1\le i\le k,\\
 w_i'=u_i^*,\quad 1\le i\le b-1,\qquad u_i'=w_i^*,\quad 1\le i\le a-1 .
\end{gather*}
It follows from the definition of $T$ that $T^*e_j^*=e_{j+1}^*$ for $1\le j\le k-1$, and that $T^*$ is zero on the other vectors of the dual basis.
Therefore $T^*e_1'=0$, $T^*e_i'=e_{i-1}'$ for $2\le i\le k$, and $T^*w_i'=T^*u_i'=0$.
For $H\in\Sigma$ the operator $H^*$ is zero on $K_0^\perp$ and maps $V^*$ into $D_0^\perp$, where
\[
 K_0^\perp=\ang{e_1',\ldots,e_{k-1}',w_1',\ldots,w_{b-1}'},\qquad
 D_0^\perp=\ang{e_1',w_1',\ldots,w_{b-1}'} .
\]
Comparing dimensions, we see that $\Sigma^*$ consists of all operators on $V^*$ with these two properties.
Thus, in the basis $e_i',w_i',u_i'$, the subalgebra $(S_{a,b})^*$ has the form $S_{b,a}$.
\end{proof}

\section{The bound for nilpotent subalgebras}
\label{sec:nil}
The proof is based on the following lemma.

\begin{lemma}\label{lem:Phi}
Let $S\subseteq M_n(\F)$ be a commutative nilpotent subalgebra, let $K=\Ann_V(S)$, and let $\mu=\dim_{\F}K$.
Let $P\colon V\to K$ be a linear map such that $Py=y$ for all $y\in K$.
For a subspace $W\subseteq V$ set $I_W=\{A\in S\mid AW=0\}$.
Then the linear map
\[
 \Phi_W\colon I_W\longrightarrow\Hom_{\F}(V/W,K),\qquad
 \Phi_W(A)(x+W)=P(Ax),
\]
is injective.
In particular, $\dim_{\F}I_W\le\mu(n-\dim_{\F}W)$.
\end{lemma}
\begin{proof}
The map $\Phi_W(A)$ is well defined, because $AW=0$.
Let $0\ne A\in I_W$.
Then $AV\ne0$ and $B(AV)=A(BV)\subseteq AV$ for all $B\in S$.
Let $j\ge0$ be the largest number such that $S^j(AV)\ne0$.
Then $S\cdot S^j(AV)=0$, that is,
\[
 0\ne S^j(AV)\subseteq AV\cap K .
\]
Hence there exists $x\in V$ such that $0\ne Ax\in K$.
For this $x$ we have $P(Ax)=Ax\ne0$, and therefore $\Phi_W(A)\ne0$.
\end{proof}

The map $P$ is not required to commute with the operators in $S$.

\begin{theorem}
\label{th:gust}
Let $\F$ be an arbitrary field, and let $S\subseteq M_n(\F)$ be a commutative nilpotent subalgebra of nilpotency index $k\ge2$.
Set $\mu=\mu(S)$ and $\nu=\nu(S)$.
Then for each $r\in\{\mu,\nu\}$ we have
\begin{equation}\label{eq:gust-sign}
 \dim_{\F}S\le k-2+r(n-k+2-r).
\end{equation}
In particular,
\begin{equation}\label{eq:gust}
 \dim_{\F}S\le
 k-2+\left\lfloor\frac{(n-k+2)^2}{4}\right\rfloor
 =n-1+\left\lfloor\frac{(n-k)^2}{4}\right\rfloor .
\end{equation}
Both bounds are sharp.
Namely, if $2\le k\le n$, then for all positive integers $a,b$ with $a+b=n-k+2$ the subalgebra $S_{a,b}$ from Notation~\ref{not:Sab} has nilpotency index $k$ and satisfies $\mu=a$, $\nu=b$, and $\dim_{\F}S_{a,b}=k-2+ab$.
For this subalgebra, equality in~\eqref{eq:gust-sign} is attained for both values of $r$, and equality in~\eqref{eq:gust} is attained if and only if $|a-b|\le1$.
\end{theorem}

\begin{proof}
Set $K=\Ann_V(S)$, so that $\mu=\dim_{\F}K$.
By Lemma~\ref{lem:chain} we have $\mu\ge1$.
Choose $v\in V$ such that $S^{k-1}v\ne0$ and set
\[
 W=K+\F v+Sv,\qquad d=\dim_{\F}W.
\]
The subspace $W$ is $S$-invariant, because $SK=0$ and $S(Sv)\subseteq Sv$.
Moreover, $v\notin K+Sv$, since $S^{k-1}(K+Sv)=0$.
In particular, $\dim_{\F}Sv\le d-1$.

Since $SW\subseteq W$ and $SK=0$, every operator $A\in S$ induces an operator on the quotient space $U=W/K$ by the rule
\[
 A(w+K)=Aw+K,\qquad w\in W.
\]
Set $S^0U=U$, and for $i\ge1$ denote by $S^iU$ the linear span of the vectors $Au$ with $A\in S^i$ and $u\in U$.
Then $S^iU=(S^iW+K)/K$ for $i\ge0$.
We have $S^{k-1}U=0$, because $S^{k-1}W=S^{k-1}v\subseteq K$.
On the other hand, $S^{k-2}U\ne0$, because the inclusion $S^{k-2}v\subseteq K$ would imply $S^{k-1}v=0$.
All $k-1$ inclusions $S^{i+1}U\subseteq S^iU$ with $0\le i\le k-2$ are strict.
Indeed, multiplying the equality $S^{i+1}U=S^iU$ by $S^{k-2-i}$, we would obtain $S^{k-1}U=S^{k-2}U$.
Hence
\begin{equation}\label{eq:gust-d}
 d-\mu=\dim_{\F}U\ge k-1 .
\end{equation}

Consider the surjective linear map $S\to Sv$ given by $A\mapsto Av$.
If $Av=0$, then $A(Bv)=B(Av)=0$ for every $B\in S$.
Since $AK=0$, the condition $Av=0$ is equivalent to $AW=0$.
Therefore, in the notation of Lemma~\ref{lem:Phi},
\begin{equation}\label{eq:gust-split}
 \dim_{\F}S=\dim_{\F}Sv+\dim_{\F}I_W .
\end{equation}
By Lemma~\ref{lem:Phi} we have $\dim_{\F}I_W\le\mu(n-d)$.
Using~\eqref{eq:gust-d} and the inequality $\mu\ge1$, we obtain
\begin{equation}\label{eq:gust-chain}
 \begin{aligned}
 \dim_{\F}S&=\dim_{\F}Sv+\dim_{\F}I_W\le d-1+\mu(n-d)\\
       &=n-1+(\mu-1)(n-d)\\
       &\le n-1+(\mu-1)(n-k+1-\mu)
        =k-2+\mu(n-k+2-\mu).
 \end{aligned}
\end{equation}
This proves~\eqref{eq:gust-sign} for $r=\mu$.

By Lemma~\ref{lem:dual}, the subalgebra $S^*$ is commutative, has the same nilpotency index and the same dimension as $S$, and satisfies $\mu(S^*)=\nu$.
Applying what we have proved to $S^*$, we obtain~\eqref{eq:gust-sign} for $r=\nu$.
For every integer $r$ we have $r(n-k+2-r)\le\lfloor(n-k+2)^2/4\rfloor$, which gives the inequality in~\eqref{eq:gust}.
The two expressions in~\eqref{eq:gust} are equal by the identity
\[
 \frac{(n-k+2)^2}{4}=\frac{(n-k)^2}{4}+n-k+1 .
\]

The statements about the subalgebras $S_{a,b}$ are proved in Lemma~\ref{lem:Sab}.
For positive integers $a,b$ with $a+b=n-k+2$, the equality $ab=\lfloor(n-k+2)^2/4\rfloor$ holds if and only if $|a-b|\le1$.
\end{proof}

\begin{remark}\label{rem:munu}
Let $S$ be a subalgebra as in Theorem~\ref{th:gust}.
By Lemma~\ref{lem:chain} we have $\dim_{\F}S\ge k-1$.
Therefore~\eqref{eq:gust-sign} implies $r(n-k+2-r)\ge1$ for $r\in\{\mu,\nu\}$, that is,
\[
 1\le\mu\le n-k+1,\qquad 1\le\nu\le n-k+1 .
\]
\end{remark}

For $r=1$ the right-hand side of~\eqref{eq:gust-sign} equals $n-1$.
We show that in this case equality is always attained.

\begin{proposition}\label{pr:r1}
Let $S\subseteq M_n(\F)$ be a commutative nilpotent subalgebra of nilpotency index $k\ge2$.
If $\mu(S)=1$ or $\nu(S)=1$, then $\dim_{\F}S=n-1$.
\end{proposition}
\begin{proof}
Let $\nu(S)=1$.
Choose $v\in V\setminus SV$.
Then $V=\F v+SV$.
Multiplying this equality by $S^i$, we obtain $S^iV=S^iv+S^{i+1}V$ for all $i\ge1$.
Since $S^kV=0$ and $S^iv\subseteq Sv$, it follows that $V=\F v+Sv$.
If $A\in S$ and $Av=0$, then $A(Sv)=S(Av)=0$ and $AV=0$, that is, $A=0$.
Hence the map $A\mapsto Av$ is injective and $\dim_{\F}S=\dim_{\F}Sv=n-1$.
If $\mu(S)=1$, then $\nu(S^*)=1$ by Lemma~\ref{lem:dual}, and $\dim_{\F}S=\dim_{\F}S^*=n-1$.
\end{proof}

\begin{proposition}\label{pr:Sabmax}
If $2\le k\le n$, then for all positive integers $a,b$ with $a+b=n-k+2$ the subalgebra $S_{a,b}$ is maximal.
\end{proposition}
\begin{proof}
Set $N=n-k+2$ and $s=\min(a,b)$.
Let $S'\supseteq S_{a,b}$ be a commutative nilpotent subalgebra of $M_n(\F)$ of nilpotency index $k'$.
Then $k'\ge k$.
Moreover, $\Ann_V(S')\subseteq\Ann_V(S_{a,b})$ and $S'V\supseteq S_{a,b}V$, whence $\mu(S')\le a$ and $\nu(S')\le b$.
Hence the number $r=\min(\mu(S'),\nu(S'))$ satisfies $1\le r\le s\le N/2$.
By Theorem~\ref{th:gust},
\[
 \begin{aligned}
 \dim_{\F}S'
 &\le k'-2+r(n-k'+2-r)\\
 &=k-2+r(N-r)-(k'-k)(r-1)\\
 &\le k-2+s(N-s)=k-2+ab=\dim_{\F}S_{a,b}.
 \end{aligned}
\]
The last inequality uses the identity $s(N-s)-r(N-r)=(s-r)(N-s-r)$, whose right-hand side is nonnegative.
Therefore $S'=S_{a,b}$.
\end{proof}

\begin{remark}\label{rem:max}
If equality is attained in~\eqref{eq:gust}, then the subalgebra $S$ is maximal.
Indeed, let $S'\supseteq S$ be a commutative nilpotent subalgebra of $M_n(\F)$ of nilpotency index $k'$.
Then $k\le k'\le n$, and for fixed $n$ the right-hand side of~\eqref{eq:gust} does not increase as $k$ grows.
Therefore $\dim_{\F}S'\le\dim_{\F}S$ and $S'=S$.
\end{remark}

\section{The bound for arbitrary commutative subalgebras}
\label{sec:general}
We now extend the bound~\eqref{eq:gust} to arbitrary commutative subalgebras.
We first consider local algebras.
For a local algebra $\LA$ with radical $J$, the quotient algebra $\LA/J$ is a field, which is called the \emph{residue field} of $\LA$.

\begin{proposition}\label{pr:local}
Let $\LA\subseteq M_n(\F)$ be a commutative local subalgebra containing $E$ whose radical $J$ has nilpotency index $k\ge2$.
Set $s=\dim_{\F}(\LA/J)$.
Then $sk\le n$ and
\begin{equation}\label{eq:local}
\begin{aligned}
 \dim_{\F}\LA&\le n+\left\lfloor\frac{(n-1-s(k-1))^2}{4}\right\rfloor\\
 &=n+\left\lfloor\frac{(n-k-(s-1)(k-1))^2}{4}\right\rfloor .
\end{aligned}
\end{equation}
\end{proposition}
\begin{proof}
Set $K=\Ann_V(J)$ and $\mu=\dim_{\F}K$.
By Lemma~\ref{lem:chain} we have $\mu\ge1$, and all inclusions in the chain
\[
 V\supset JV\supset J^2V\supset\cdots\supset J^{k-1}V\supset J^kV=0
\]
are strict.
The subspaces $J^iV$ are $\LA$-invariant, and the radical $J$ annihilates each quotient space $J^iV/J^{i+1}V$.
Therefore these quotient spaces are nonzero vector spaces over the field $\LA/J$, and each of them has dimension at least $s$ over $\F$.
Hence $n\ge sk$.

Choose $v\in V$ such that $J^{k-1}v\ne0$ and set
\[
 W=K+\LA v,\qquad d=\dim_{\F}W .
\]
The subspaces $K$ and $W$ are $\LA$-invariant.
Let $A\in\LA$ and $Av=0$.
Then the matrix $A$ is not invertible, and since the algebra $\LA$ is local, we obtain $A\in J$.
Hence $AK=0$ and $A(\LA v)=\LA(Av)=0$, that is, $AW=0$.
Thus the kernel of the linear map $\LA\to\LA v$ given by $A\mapsto Av$ coincides with the subspace $I_W=\{A\in J\mid AW=0\}$ from Lemma~\ref{lem:Phi} applied to the subalgebra $J$.
By this lemma,
\begin{equation}\label{eq:local-B}
 \dim_{\F}\LA=\dim_{\F}\LA v+\dim_{\F}I_W\le d+\mu(n-d)=n+(\mu-1)(n-d).
\end{equation}

Consider the quotient space $U=W/K$ with the induced action of $\LA$.
As in the proof of Theorem~\ref{th:gust}, set $J^0U=U$, and for $i\ge1$ denote by $J^iU$ the linear span of the vectors $Au$ with $A\in J^i$ and $u\in U$.
We have $J^{k-1}U=0$, because $J^{k-1}W=J^{k-1}\LA v\subseteq K$.
On the other hand, $J^{k-2}U\ne0$, because the inclusion $J^{k-2}v\subseteq K$ would imply $J^{k-1}v=0$.
Therefore all $k-1$ inclusions $J^{i+1}U\subseteq J^iU$ with $0\le i\le k-2$ are strict.
Each quotient space $J^iU/J^{i+1}U$ is annihilated by the radical $J$ and is a nonzero vector space over the field $\LA/J$.
Hence
\[
 d-\mu=\dim_{\F}U\ge s(k-1).
\]

Set $t=\mu-1$ and $q=n-1-s(k-1)$.
Then $0\le n-d\le q-t$, whence $0\le t\le q$, and by~\eqref{eq:local-B}
\[
 \dim_{\F}\LA\le n+t(q-t)\le n+\left\lfloor\frac{q^2}{4}\right\rfloor .
\]
The equality of the two expressions in~\eqref{eq:local} is verified directly.
\end{proof}

For $s=1$ the right-hand side of~\eqref{eq:local} equals $n+\lfloor(n-k)^2/4\rfloor$, and for $s\ge2$ it is strictly smaller if $n-k\ge2$.

\begin{theorem}\label{th:general}
Let $\F$ be an arbitrary field, and let $\LA\subseteq M_n(\F)$ be a commutative subalgebra whose radical has nilpotency index $k\ge2$.
Then
\begin{equation}\label{eq:gust-general}
 \dim_{\F}\LA\le n+\left\lfloor\frac{(n-k)^2}{4}\right\rfloor
 =k-1+\left\lfloor\frac{(n-k+2)^2}{4}\right\rfloor ,
\end{equation}
and this bound is sharp for every $2\le k\le n$.
\end{theorem}
\begin{proof}
We first show that we may assume $E\in\LA$.
Let $E\notin\LA$ and $\LA^+=\F E\oplus\LA$.
Then $\LA$ is an ideal of the algebra $\LA^+$, and $\LA^+/\LA\simeq\F$.
The image of the nilpotent ideal $\rad\LA^+$ in the field $\LA^+/\LA$ is zero, so $\rad\LA^+\subseteq\LA$.
Hence $\rad\LA^+$ is a nilpotent ideal of $\LA$, and therefore $\rad\LA^+\subseteq\rad\LA$.
Conversely, $\rad\LA$ is a nilpotent ideal of $\LA^+$, so $\rad\LA\subseteq\rad\LA^+$.
Thus
\begin{equation}\label{eq:plus}
 \rad\LA^+=\rad\LA,\qquad \dim_{\F}\LA^+=\dim_{\F}\LA+1,
\end{equation}
and it suffices to prove~\eqref{eq:gust-general} for $\LA^+$.

Let $E\in\LA$.
We use the Peirce decomposition~\eqref{eq:decomp} from Lemma~\ref{lem:decomp}.
Set $n_i=\dim_{\F}\epsilon_iV$ and $s_i=\dim_{\F}(\LA_i/J_i)$.
By~\eqref{eq:idemp} we have
\[
 V=\epsilon_1V\oplus\cdots\oplus\epsilon_lV,\qquad \sum_{i=1}^{l}n_i=n.
\]
Every element $g\in\LA_i$ satisfies $g=g\epsilon_i$ and is therefore uniquely determined by its action on $\epsilon_iV$.
Hence $\LA_i$ can be identified with a local subalgebra of $\End_{\F}(\epsilon_iV)$ containing the identity operator.
Denote by $k_i$ the nilpotency index of $J_i$, with the convention that $k_i=1$ if $J_i=0$.
It follows from the equality $\rad\LA=J_1\oplus\cdots\oplus J_l$ that $\max_i k_i=k$.

If $J_i=0$, then the algebra $\LA_i$ is a field and $\epsilon_iV$ is a nonzero vector space over this field, whence $\dim_{\F}\LA_i\le n_i$.
In this case we set $q_i=0$.
If $J_i\ne0$, we set $q_i=n_i-1-s_i(k_i-1)$.
Then $q_i\ge0$ and $\dim_{\F}\LA_i\le n_i+\lfloor q_i^2/4\rfloor$ by Proposition~\ref{pr:local}.
Thus in both cases
\begin{equation}\label{eq:xi}
 0\le q_i\le n_i-1,\qquad \dim_{\F}\LA_i\le n_i+\left\lfloor\frac{q_i^2}{4}\right\rfloor .
\end{equation}

Choose an index $j$ such that $k_j=k$.
Then $q_j=n_j-1-s_j(k-1)$, whence
\begin{equation}\label{eq:sumx}
\begin{aligned}
 \sum_{i=1}^{l}q_i&\le n_j-1-s_j(k-1)+\sum_{i\ne j}(n_i-1)\\
 &=n-k-(l-1)-(s_j-1)(k-1).
\end{aligned}
\end{equation}
For nonnegative integers $x,y$ we have $\lfloor x^2/4\rfloor+\lfloor y^2/4\rfloor\le\lfloor(x+y)^2/4\rfloor$.
Hence
\begin{equation}\label{eq:general-chain}
 \dim_{\F}\LA
 \le n+\sum_{i=1}^{l}\left\lfloor\frac{q_i^2}{4}\right\rfloor
 \le n+\left\lfloor\frac{(\sum_{i=1}^{l}q_i)^2}{4}\right\rfloor
 \le n+\left\lfloor\frac{(n-k)^2}{4}\right\rfloor.
\end{equation}
The equality of the two expressions in~\eqref{eq:gust-general} follows from~\eqref{eq:gust}.

We now prove that the bound is sharp.
Let $2\le k\le n$ and $|a-b|\le1$, where $a+b=n-k+2$.
The algebra $\F E\oplus S_{a,b}$ is commutative, its radical is equal to $S_{a,b}$ and has nilpotency index $k$, and by Lemma~\ref{lem:Sab} its dimension is $k-1+\lfloor(n-k+2)^2/4\rfloor$.
\end{proof}

\begin{remark}\label{rem:schur}
For $k=2$ inequality~\eqref{eq:gust} takes the form $\dim_{\F}S\le\lfloor n^2/4\rfloor$, and the right-hand side of~\eqref{eq:gust-general} equals $\lfloor n^2/4\rfloor+1$.
For fixed $n$, the right-hand sides of both inequalities do not increase as $k$ grows.
For $n\ge5$ and $k=n,\ n-1,\ n-2,\ n-3$, the right-hand side of~\eqref{eq:gust} equals $n-1,\ n-1,\ n,\ n+1$, respectively.
\end{remark}

Theorem~\ref{th:general} does not cover commutative subalgebras with zero radical.
Let $\LA\subseteq M_n(\F)$ be such a subalgebra.
We show that $\dim_{\F}\LA\le n$.
By~\eqref{eq:plus} we may assume that $E\in\LA$.
In the decomposition~\eqref{eq:decomp} from Lemma~\ref{lem:decomp}, all radicals $J_i$ are zero.
As shown in the proof of Theorem~\ref{th:general}, in this case $\dim_{\F}\LA_i\le\dim_{\F}\epsilon_iV$ for all $i$.
Summing over $i$, we obtain $\dim_{\F}\LA\le n$.
Since $n\le\lfloor n^2/4\rfloor+1$, this and Theorem~\ref{th:general} imply Schur's inequality $\dim_{\F}\LA\le\lfloor n^2/4\rfloor+1$ for an arbitrary commutative subalgebra $\LA\subseteq M_n(\F)$.

\section{Cases of equality}
\label{sec:equal}
In this section we describe the subalgebras for which equality is attained in the bounds of Theorems~\ref{th:gust} and~\ref{th:general}.
Set $N=n-k+2$.

\begin{theorem}\label{th:equal}
Let $S\subseteq M_n(\F)$ be a commutative nilpotent subalgebra of nilpotency index $k\ge2$, and let $\mu=\mu(S)$ and $\nu=\nu(S)$.
Suppose that for some $r\in\{\mu,\nu\}$ we have $r\ge2$ and
\begin{equation}\label{eq:A}
 \dim_{\F}S=k-2+r(N-r).
\end{equation}
Then $\mu+\nu=N$ and the subalgebra $S$ is conjugate to $S_{\mu,\nu}$.
\end{theorem}
\begin{proof}
First let $r=\mu$.
Set $K=\Ann_V(S)$ and $D=SV$.
As in the proof of Theorem~\ref{th:gust}, choose $v\in V$ such that $S^{k-1}v\ne0$ and set
\[
 W=K+\F v+Sv,\qquad d=\dim_{\F}W,\qquad U=W/K,
\]
where the operators $A\in S$ act on $U$ by the rule $A(w+K)=Aw+K$.
All statements from the proof of Theorem~\ref{th:gust}, in particular~\eqref{eq:gust-d} and~\eqref{eq:gust-chain}, hold for these subspaces.
Choose a map $P$ as in Lemma~\ref{lem:Phi} and set $I=I_W$ and $\Phi=\Phi_W$.

\emph{Step~1.}
By~\eqref{eq:A}, all inequalities in~\eqref{eq:gust-chain} become equalities.
Since $\mu\ge2$, we obtain
\begin{equation}\label{eq:eq1}
 d=\mu+k-1,\qquad \dim_{\F}Sv=d-1,\qquad \dim_{\F}I=\mu(n-d).
\end{equation}
In particular, the map $\Phi\colon I\to\Hom_{\F}(V/W,K)$ is an isomorphism.
We have $v\notin D+K$, since $S^{k-1}(D+K)=0$ and $S^{k-1}v\ne0$.
Therefore $\dim_{\F}(K+Sv)=d-1=\dim_{\F}Sv$, whence
\begin{equation}\label{eq:eq2}
 K\subseteq Sv,\qquad W=\F v\oplus Sv,\qquad D\cap W=Sv .
\end{equation}
The last equality follows from the inclusion $Sv\subseteq D$ and the condition $v\notin D$.

Let $k=2$.
Then $SD=0$, that is, $D\subseteq K$, and~\eqref{eq:eq2} gives $D=K=Sv$.
Hence every operator $A\in S$ satisfies $A(K)=0$ and $A(V)\subseteq K$.
The space of all operators with these properties has dimension $\mu(n-\mu)$, which equals $\dim_{\F}S$ by~\eqref{eq:A}.
Therefore $S$ coincides with this space.
For $k=2$ we have $D_0=K_0$ and $S_{a,b}=\Sigma$ in Notation~\ref{not:Sab}, so $S$ is conjugate to $S_{\mu,n-\mu}$ and $\nu=n-\mu=N-\mu$.
In what follows we assume that $k\ge3$.

\emph{Step~2.}
By~\eqref{eq:eq1} we have $\dim_{\F}U=k-1$.
Since all $k-1$ inclusions $S^{i+1}U\subset S^iU$ with $0\le i\le k-2$ are strict, each of the quotient spaces $S^iU/S^{i+1}U$ is one-dimensional.
For $i=1$, taking~\eqref{eq:eq2} into account, we obtain $\dim_{\F}\bigl(Sv/(S^2v+K)\bigr)=1$.
Therefore there exists an operator $T\in S$ such that
\[
 Sv=\F Tv+S^2v+K .
\]
Multiplying this equality by $S^{j-1}$ with $j\ge2$ and using commutativity, we obtain $S^jv=T(S^{j-1}v)+S^{j+1}v$.
For $j=2$ this and the equality $TK=0$ imply $S^2v=\F T^2v+S^3v$.
By induction we then obtain $S^jv=\F T^jv+S^{j+1}v$ for $2\le j\le k-1$.
Since $S^kv=0$ and $S^{k-1}v\ne0$, we have $T^{k-1}v\ne0$ and
\begin{equation}\label{eq:B}
 S^2v=\ang{T^2v,\ldots,T^{k-1}v},\qquad S^2v\cap K=\F T^{k-1}v .
\end{equation}
Indeed, the vectors $v,Tv,\ldots,T^{k-1}v$ are linearly independent, and a linear combination of the vectors $T^2v,\ldots,T^{k-1}v$ is annihilated by $T$ only if it is proportional to $T^{k-1}v$.

\emph{Step~3.}
We show that $IV\subseteq Sv$.
Let $B\in I$ be such that the map $\Phi(B)$ has rank one.
Suppose that $Bx\notin W$ for some $x\in V$.
Since $\Phi$ is surjective and $\dim_{\F}K\ge2$, there exists $A\in I$ such that $\Phi(A)(Bx+W)\notin\Img\Phi(B)$, that is, $P(ABx)\notin\Img\Phi(B)$.
On the other hand, $P(ABx)=P(BAx)=\Phi(B)(Ax+W)\in\Img\Phi(B)$.
This contradiction shows that $BV\subseteq W$.
The maps of rank one span $\Hom_{\F}(V/W,K)$, and $\Phi$ is an isomorphism.
Therefore $IV\subseteq W$.
Since $IV\subseteq SV=D$, it follows from~\eqref{eq:eq2} that $IV\subseteq Sv$.

\emph{Step~4.}
We show that $D=Sv$.
Suppose that $D\not\subseteq W$.
Let $j\ge0$ be the largest number such that $S^jD\not\subseteq W$, and let $x\in S^jD\setminus W$.
Then $Sx\subseteq W$, so $B(Ax)=A(Bx)=0$ for all $A\in I$ and $B\in S$.
Hence $Ax\in K$ and $\Phi(A)(x+W)=Ax$ for all $A\in I$.
Since $x\notin W$ and $\Phi$ is surjective, we obtain $\{Ax\mid A\in I\}=K$.
On the other hand, $x\in D=SV$, so for $A\in I$ we have $Ax\in S(IV)\subseteq S(Sv)=S^2v$ by Step~3.
Thus $K\subseteq S^2v$, which contradicts~\eqref{eq:B} and the inequality $\mu\ge2$.
Hence $D\subseteq W$, and~\eqref{eq:eq2} gives $D=Sv$.
In particular,
\[
 \nu=n-\dim_{\F}D=n-d+1=N-\mu .
\]

\emph{Step~5.}
Set $a=\mu$, $b=\nu$, and
\[
 \Sigma=\{H\in\End_{\F}(V)\mid H(D)=0,\ H(V)\subseteq K\}.
\]
Since $K\subseteq D$, $SK=0$, and $SV=D$, we have $\Sigma^2=0$ and $S\Sigma=\Sigma S=0$.
Therefore $S+\Sigma$ is a commutative nilpotent subalgebra of nilpotency index $k$ with $\Ann_V(S+\Sigma)=K$.
By Theorem~\ref{th:gust} and equality~\eqref{eq:A}, its dimension does not exceed $\dim_{\F}S$.
Hence $\Sigma\subseteq S$.

Set $e_i=T^{k-i}v$ for $1\le i\le k$.
Then $e_1\in K$ and $e_k=v$.
Extend $e_1$ to a basis $e_1,w_1,\ldots,w_{a-1}$ of $K$.
By Step~2 we have $Sv=\ang{e_1,\ldots,e_{k-1}}+K$, and by~\eqref{eq:eq1} the dimension of $Sv$ is $k+a-2$.
Therefore the vectors $e_1,\ldots,e_{k-1},w_1,\ldots,w_{a-1}$ form a basis of $D=Sv$, and together with $e_k$ they form a basis of $W$.
Extend it to a basis of $V$ by vectors $u_1,\ldots,u_{b-1}$.

Since $Te_i=e_{i-1}$ for $2\le i\le k$, we have $D=T(W)+K$.
Therefore for each $u_j$ there exists $z_j\in W$ such that $Tu_j-Tz_j\in K$.
Replacing $u_j$ by $u_j-z_j$, we may assume that $Tu_j\in K$.
Let $H$ be the operator that is zero on $W$ and satisfies $Hu_j=Tu_j$ for all $j$.
Then $H\in\Sigma\subseteq S$ and $T_0=T-H\in S$.
The operator $T_0$ coincides with $T$ on $W$ and is zero on all the vectors $u_j$.
In the constructed basis we have
\[
 K=\ang{e_1,w_1,\ldots,w_{a-1}},\qquad
 D=\ang{e_1,\ldots,e_{k-1},w_1,\ldots,w_{a-1}},
\]
and the operator $T_0$ acts in the same way as the operator $T$ from Notation~\ref{not:Sab}.
Hence the subspace $\ang{T_0,\ldots,T_0^{k-1}}+\Sigma$ has the form $S_{a,b}$.
It is contained in $S$ and by Lemma~\ref{lem:Sab} has dimension $k-2+ab=\dim_{\F}S$.
Therefore $S$ coincides with this subalgebra, which completes the proof in the case $r=\mu$.

Now let $r=\nu$.
By Lemma~\ref{lem:dual}, the subalgebra $S^*$ has the same nilpotency index and the same dimension as $S$, and $\mu(S^*)=\nu$ and $\nu(S^*)=\mu$.
By what we have proved, $\mu=N-\nu$ and $S^*\sim S_{\nu,\mu}$.
Hence $S=(S^*)^*\sim(S_{\nu,\mu})^*\sim S_{\mu,\nu}$ by Lemma~\ref{lem:Sab}.
\end{proof}

\begin{corollary}\label{cor:eqmax}
Let $S\subseteq M_n(\F)$ be a commutative nilpotent subalgebra of nilpotency index $k\ge2$.
If equality in~\eqref{eq:gust-sign} is attained for at least one $r\in\{\mu,\nu\}$, then the subalgebra $S$ is maximal.
\end{corollary}
\begin{proof}
If $r\ge2$, then the subalgebra $S$ is conjugate to $S_{\mu,\nu}$ by Theorem~\ref{th:equal} and is maximal by Proposition~\ref{pr:Sabmax}.
Let $r=1$, and let $S'\supseteq S$ be a commutative nilpotent subalgebra of $M_n(\F)$.
Since $\Ann_V(S')\subseteq\Ann_V(S)$ and $S'V\supseteq SV$, we have $\mu(S')\le\mu(S)$ and $\nu(S')\le\nu(S)$.
By Lemma~\ref{lem:chain} the numbers $\mu(S')$ and $\nu(S')$ are positive, so $\mu(S')=1$ or $\nu(S')=1$.
By Proposition~\ref{pr:r1} we obtain $\dim_{\F}S'=n-1=\dim_{\F}S$, whence $S'=S$.
\end{proof}

\begin{corollary}\label{cor:extremal}
Let $2\le k\le n-2$, and let $S\subseteq M_n(\F)$ be a commutative nilpotent subalgebra of nilpotency index $k$.
The equality
\[
 \dim_{\F}S=k-2+\left\lfloor\frac{N^2}{4}\right\rfloor
\]
holds if and only if $S$ is conjugate to a subalgebra $S_{a,b}$ with $a+b=N$ and $|a-b|\le1$.
The number of conjugacy classes of such subalgebras is one if $n-k$ is even and two if $n-k$ is odd.
\end{corollary}
\begin{proof}
Sufficiency follows from Theorem~\ref{th:gust}.
Suppose that the stated equality holds.
By~\eqref{eq:gust-sign} with $r=\mu$ we have
\[
 \left\lfloor\frac{N^2}{4}\right\rfloor\le\mu(N-\mu)\le\left\lfloor\frac{N^2}{4}\right\rfloor .
\]
Therefore $\mu\in\{\lfloor N/2\rfloor,\lceil N/2\rceil\}$, and since $N\ge4$, we obtain $\mu\ge2$.
Thus equality~\eqref{eq:A} holds with $r=\mu$, and by Theorem~\ref{th:equal} the subalgebra $S$ is conjugate to $S_{\mu,\nu}$, where $\mu+\nu=N$ and $|\mu-\nu|\le1$.
For even $N$ we have $a=b$.
For odd $N$ the subalgebras $S_{a,b}$ and $S_{b,a}$ with $a\ne b$ are not conjugate, because $\mu(S_{a,b})=a$ and $\mu(S_{b,a})=b$.
\end{proof}

We now consider the remaining values $k=n$ and $k=n-1$.

\begin{proposition}\label{pr:boundary}
Let $S\subseteq M_n(\F)$ be a commutative nilpotent subalgebra of nilpotency index $k$.
\begin{enumerate}[label=\textup{(\arabic*)}]
\item If $k=n$, then $\dim_{\F}S=n-1$ and $S$ is conjugate to $S_{1,1}$.
\item If $k=n-1\ge2$, then the equality $\dim_{\F}S=n-1$ holds if and only if $\mu(S)=1$ or $\nu(S)=1$.
\end{enumerate}
\end{proposition}
\begin{proof}
(1) By Lemma~\ref{lem:chain} and Theorem~\ref{th:gust} we have $n-1\le\dim_{\F}S\le n-1$.
All inclusions in the chain $S\supset S^2\supset\cdots\supset S^{n-1}\supset0$ are strict, so $\dim_{\F}(S/S^2)=1$.
Choose $T\in S\setminus S^2$.
From $S=\F T+S^2$ we successively obtain $S^i=\F T^i+S^{i+1}$ for all $i\ge1$.
Hence $S=\ang{T,\ldots,T^{n-1}}$ and $T^{n-1}\ne0$.
Thus the Jordan form of the matrix $T$ consists of a single block of order $n$, and $S$ is conjugate to $S_{1,1}$.

(2) Sufficiency is proved in Proposition~\ref{pr:r1}.
Let $\dim_{\F}S=n-1$ and $\mu=\mu(S)\ge2$.
In this case $N=3$, and~\eqref{eq:gust-sign} with $r=\mu$ gives $n-1\le n-3+\mu(3-\mu)$.
Hence $\mu=2$, and equality~\eqref{eq:A} holds with $r=\mu$.
By Theorem~\ref{th:equal} we have $\nu(S)=N-\mu=1$.
\end{proof}

\begin{remark}\label{rem:n-1}
Let $k=n-1$.
For $n=3$ every subalgebra of maximum dimension is conjugate to $S_{1,2}$ or $S_{2,1}$.
Indeed, in this case $k=2$ and $N=3$.
The equality $S^2=0$ implies $SV\subseteq\Ann_V(S)$, that is, $3-\nu\le\mu$, and by Remark~\ref{rem:munu} we have $\mu\le2$ and $\nu\le2$.
Therefore at least one of the numbers $\mu,\nu$ equals $2$.
If $\dim_{\F}S=2$, then equality~\eqref{eq:A} holds for this number, and it remains to apply Theorem~\ref{th:equal}.

For $n\ge4$ there exist subalgebras of maximum dimension that are conjugate neither to $S_{1,2}$ nor to $S_{2,1}$.
Let
\[
 R=\F[x,y]/(x^{n-1},\ xy,\ y^2-x^{n-2}) .
\]
The elements $1,x,x^2,\ldots,x^{n-2},y$ form a basis of the algebra $R$, and its radical $J=\ang{x,\ldots,x^{n-2},y}$ satisfies $J^{n-2}=\F x^{n-2}\ne0$ and $J^{n-1}=0$.
The operators of multiplication by elements of $J$ on the $n$-dimensional space $R$ form a commutative nilpotent subalgebra $S\subseteq M_n(\F)$ of nilpotency index $n-1$ and dimension $n-1$.
For this subalgebra $SV=J$ and $\Ann_V(S)=\F x^{n-2}$, so that $\mu(S)=\nu(S)=1$, whereas for $S_{1,2}$ and $S_{2,1}$ the sum of these numbers equals $3$.
\end{remark}

We now turn to arbitrary commutative subalgebras.

\begin{theorem}\label{th:equal-general}
Let $2\le k\le n-2$, and let $\LA\subseteq M_n(\F)$ be a commutative subalgebra whose radical has nilpotency index $k$.
The equality
\[
 \dim_{\F}\LA=n+\left\lfloor\frac{(n-k)^2}{4}\right\rfloor
\]
holds if and only if $\LA$ is conjugate to an algebra $\F E\oplus S_{a,b}$ with $a+b=N$ and $|a-b|\le1$.
The number of conjugacy classes of such subalgebras is one if $n-k$ is even and two if $n-k$ is odd.
\end{theorem}
\begin{proof}
Sufficiency is proved in Theorem~\ref{th:general}.
Suppose that the stated equality holds.
Then $E\in\LA$, since otherwise the algebra $\LA^+$ from~\eqref{eq:plus} would contradict inequality~\eqref{eq:gust-general}.
Set $J=\rad\LA$ and $m=n-k$.
Consider the Peirce decomposition~\eqref{eq:decomp} of $\LA$.
As in the proof of Theorem~\ref{th:general}, set $n_i=\dim_{\F}\epsilon_iV$ and $s_i=\dim_{\F}(\LA_i/J_i)$, denote by $k_i$ the nilpotency index of $J_i$, where $k_i=1$ if $J_i=0$, and choose an index $j$ such that $k_j=k$.
Set $q_i=0$ if $J_i=0$ and $q_i=n_i-1-s_i(k_i-1)$ if $J_i\ne0$.
Then inequalities~\eqref{eq:sumx} and~\eqref{eq:general-chain} hold.

Since $m\ge2$, we have $\lfloor m^2/4\rfloor>\lfloor(m-1)^2/4\rfloor$.
If $\sum_iq_i\le m-1$, then~\eqref{eq:general-chain} would imply $\dim_{\F}\LA\le n+\lfloor(m-1)^2/4\rfloor$.
Therefore $\sum_iq_i=m$, and~\eqref{eq:sumx} gives
\[
 l=1,\qquad s_j=1 .
\]
Thus the algebra $\LA$ is local and $\dim_{\F}(\LA/J)=1$.
By Lemma~\ref{lem:decomp} we have $\LA=\F E\oplus J$, whence $\dim_{\F}J=n-1+\lfloor(n-k)^2/4\rfloor$.
By Corollary~\ref{cor:extremal} the subalgebra $J$ is conjugate to $S_{a,b}$, where $a+b=N$ and $|a-b|\le1$.
Then $\LA$ is conjugate to $\F E\oplus S_{a,b}$.
The algebras $\F E\oplus S_{a,b}$ and $\F E\oplus S_{b,a}$ with $a\ne b$ are not conjugate, because their radicals are not conjugate.
\end{proof}

\begin{proposition}\label{pr:boundary-general}
Let $\LA\subseteq M_n(\F)$ be a commutative subalgebra of dimension $n$ whose radical $J$ has nilpotency index $k$.
\begin{enumerate}[label=\textup{(\arabic*)}]
\item If $k=n$, then $\LA$ is conjugate to $\F E\oplus S_{1,1}$.
\item If $k=n-1\ge2$, then either $\LA=\F E\oplus J$, where $J$ is a commutative nilpotent subalgebra of nilpotency index $n-1$ with $\mu(J)=1$ or $\nu(J)=1$, or $\LA$ is conjugate to the algebra of all matrices of the form
\begin{equation}\label{eq:block}
 \begin{pmatrix}cE'+Y&0\\0&c'\end{pmatrix},\qquad c,c'\in\F,\quad Y\in\ang{T',\ldots,(T')^{n-2}},
\end{equation}
where $E'$ is the identity matrix and $T'$ is the nilpotent Jordan block, both of order $n-1$.
\end{enumerate}
\end{proposition}
\begin{proof}
In both cases the right-hand side of~\eqref{eq:gust-general} equals $n$.
Therefore $E\in\LA$, as in the proof of Theorem~\ref{th:equal-general}.

(1) By Proposition~\ref{pr:boundary} we have $\dim_{\F}J=n-1$ and $J\sim S_{1,1}$.
Since $\F E\cap J=0$, we obtain $\LA=\F E\oplus J$.

(2) Consider the Peirce decomposition~\eqref{eq:decomp} of $\LA$ and set $n_i=\dim_{\F}\epsilon_iV$ and $s_i=\dim_{\F}(\LA_i/J_i)$.
Since $J=J_1\oplus\cdots\oplus J_l$, there is an index $j$ such that the radical $J_j$ has nilpotency index $n-1$.
The algebra $\LA_j$ can be identified with a local subalgebra of $\End_{\F}(\epsilon_jV)$ containing the identity operator.
By Proposition~\ref{pr:local} applied to this subalgebra, we have $s_j(n-1)\le n_j\le n$.
Since $n\ge3$, it follows that $s_j=1$ and $n_j\ge n-1$.
Hence either $l=1$, or $l=2$ and the other summand of the decomposition~\eqref{eq:decomp} acts on a one-dimensional space.

Let $l=1$.
Then by Lemma~\ref{lem:decomp} we have $\LA=\F E\oplus J$ and $\dim_{\F}J=n-1$.
By Proposition~\ref{pr:boundary} we obtain $\mu(J)=1$ or $\nu(J)=1$.

Let $l=2$.
We may assume that $j=1$, so that $n_1=n-1$ and $n_2=1$.
Then $J_2=0$ and $\LA_2=\F\epsilon_2$, and $\LA_1=\F\epsilon_1\oplus J_1$ by Lemma~\ref{lem:decomp}.
The nilpotency index of the subalgebra $J_1\subseteq\End_{\F}(\epsilon_1V)$ is equal to the dimension of the space $\epsilon_1V$.
By Proposition~\ref{pr:boundary}, in a suitable basis of $\epsilon_1V$ the subalgebra $J_1$ coincides with $\ang{T',\ldots,(T')^{n-2}}$.
Adding a nonzero vector of $\epsilon_2V$ to this basis, we obtain~\eqref{eq:block}.
\end{proof}

\begin{remark}\label{rem:converse}
Conversely, all algebras listed in Proposition~\ref{pr:boundary-general} have dimension $n$, and their radicals have nilpotency index $k$.
For the first alternative in part~(2) this follows from Proposition~\ref{pr:r1}, and in the other cases it is verified directly.
\end{remark}

\end{document}